\documentclass[12pt,reqno]{amsart}
\usepackage{amsmath}
\usepackage{amsthm}
\usepackage{amssymb}
\usepackage{bbm}
\usepackage{array}
\usepackage{hyperref}
\usepackage[sort]{cite}
\usepackage[notcite,notref,final]{showkeys}
\usepackage{geometry}\usepackage{enumerate}
\usepackage{tikz}
\usepackage{mathabx}

\newtheorem{lemma}{Lemma}[section]
\newtheorem{remark}[lemma]{Remark}

\newtheorem{proposition}[lemma]{Proposition}
\newtheorem{theorem}[lemma]{Theorem}

\newtheorem{definition}[lemma]{Definition}

\newtheorem{setting}[lemma]{Setting}
\theoremstyle{definition}
\newcommand{\R}{\mathbb{R}}
\newcommand{\E}{\mathbb{E}}
\newcommand{\N}{\mathbb{N}}
\renewcommand{\P}{\mathbb{P}}
\newcommand{\Z}{\mathbb{Z}}\newcommand{\F}{\mathbb{F}}
\newcommand{\1}{\mathbbm{1}}
\newcommand{\depth}{\mathcal{L}}
\newcommand{\maxdim }{\mathbf{d}}

\newcommand{\depthRes}{\mathbb{L}}
\newcommand{\maxdimRes }{\mathfrak{d}}

\newcommand{\pr}{\mathsf{pr}}

\providecommand{\bfN}{{\ensuremath{\mathbf{N}}}}

\author[A. Neufeld]{Ariel Neufeld}
\address{Division of Mathematical Sciences, School of Physical and Mathematical Sciences, Nanyang Technological University, Singapore}
\email{ariel.neufeld@ntu.edu.sg}

\author[T.A. Nguyen]{Tuan Anh Nguyen}
\address{Faculty of Mathematics, Bielefeld University, Germany}
\email{tnguyen@math.uni-bielefeld.de}
\thanks{Financial support by  MOE AcRF Tier 2 Grant   MOE-T2EP20225-0011 is gratefully acknowledged.}
\keywords{curse of dimensionality, high-dimensional PDEs, residual neural networks, information
based complexity,  multilevel Picard approximations, gradient-dependent nonlinearity}
\title[ResNets]{Residual neural network representations and\\ approximation complexity for semilinear heat equations \\with gradient-dependent nonlinearities}

\allowdisplaybreaks
\begin{document}

\begin{abstract}We establish polynomial upper bounds on the approximation complexity of residual neural networks for semilinear heat equations with \emph{gradient-dependent nonlinearities}, extending the result of Mukhammadiev and Salimova (arXiv:2609.03626v1) for globally Lipschitz continuous, \emph{gradient-independent} nonlinearities. For any fixed continuous activation function, we show that polynomial approximation complexity of the terminal condition and nonlinearity transfers to the solution \emph{and its spatial gradient}, provided that the data approximations satisfy suitable accuracy, growth, and Lipschitz conditions. More precisely, there exists $\eta>0$ such that, for every spatial dimension $d\in\mathbb N$ and accuracy $\varepsilon\in(0,1)$, a residual network with at most $\eta d^\eta\varepsilon^{-\eta}$ parameters jointly approximates the solution and its spatial gradient in the $L^2$-sense with error at most $\varepsilon$. The proof combines an exact residual network representation of vector-valued multilevel Picard approximations with existing perturbation and multilevel Picard error estimates. This representation uses shortcut connections and vector-valued accumulators to combine networks of different depths and widths, with explicit bounds on the total length and maximum dimension of the resulting networks.
\end{abstract}
\maketitle

\section{Introduction}

Feedforward neural networks (FNNs) have been shown to overcome the curse of dimensionality in the numerical approximation of PDEs. The first results
of this type considered linear equations.
For polynomial parameter bounds for Black--Scholes and
Kolmogorov equations we refer to \cite{grohs2023proof,JSW2021,EGJS2022}. Furthermore, for the generalization error we refer to
\cite{BGJ2020}, for
 space-time approximations  to
\cite{Hornung2025}, for
 option prices under exponential L\'evy models to
\cite{gonon2021deep}
 and for the Poisson equation with
Dirichlet boundary conditions to \cite{Grohs2020}.
Moreover, for the case of linear PIDEs based on jump processes we refer to \cite{gonon2023deep}.
There are several papers extending these results to the case of semi-linear PDEs. 
We refer to \cite{hutzenthaler2020proof,AJKP2024,HJKP2021}
for the case of semi-linear heat equations with gradient-independent non-linearities. 
We refer to 
\cite{cioica2022deep,Neufeld2026a} for the case of semi-linear Kolmogorov PDEs 
 with gradient-independent non-linearities
and to
\cite{neufeldnguyenwu2023deep}
for the case of PIDEs based on jump processes with gradient-independent non-linearities. For the case of semi-linear heat equations with gradient-dependent non-linearities we refer to \cite{neufeld2024rectified}.

Residual neural networks (ResNets) were introduced in \cite{He2016,He2016a}. They have a lot of real-world applications in, e.g.,  
healthcare and medical imaging \cite{Xu2023},
autonomous vehicles \cite{Galvao2021,Musunuri2022},
remote sensing and environment \cite{Helber2018,Li2020,Zhao2023},
industrial automation \cite{Zheng2021,Wang2025},
security and biometrics \cite{Imaoka2021,Mandal2021}, and
retail and E-commerce \cite{Yang2017}.
The main difference between 
FNNs and ResNets is that ResNets
are characterized by the
existence of shortcut connections. More specifically, in the case of when the shortcut is the identity mapping, the $i$-th
residual update has the form
$x_i = x_{i-1} +F_i(x_{i-1}),$
where $F_i$ is the realization of the $i$-th residual branch, which is a realization of an FNN. This equation can be considered as one
step of an explicit Euler discretization of an ordinary differential equation. This interpretation was developed by, e.g.,
\cite{E2017,Haber2017,Lu2018,Chen2018}. 
The  framework of ResNets is introduced to 
address the degradation problem (cf. \cite{He2016}): 
If we make a  feedforward network very deep and train it to convergence, it can actually suffer from the fact that accuracy drops simply because the network architecture makes deep optimization overly difficult. 
Moreover, a standard neural network represents a static, algebraic composition of layers. While it can approximate functions well, it lacks a structural bias toward physical laws. In contrast to this, ResNets mathematically mirror time-discretization  of ordinary differential equations.  Once fully trained, a ResNet approximately encodes a continuous flow or dynamical system. This gives hope that ResNets are significantly more powerful and stable when deployed to approximate complex solutions for high-dimensional PDEs.


However, theoretical results establishing that ResNets are capable of overcoming the curse of dimensionality in the approximation of solutions of PDEs  remain limited. For ResNets, \cite{Baggenstos2023} proved that the curse of dimensionality can be overcome in the approximation of solutions of \emph{linear} Kolmogorov PDEs with constant diffusion coefficients. More recently, \cite{Mukhammadiev2026} established a corresponding result for semilinear heat equations with globally Lipschitz continuous, \emph{gradient-independent} nonlinearities. More precisely, assuming that the input functions can be approximated by residual neural networks without the curse of dimensionality, \cite{Mukhammadiev2026} proved that there exist $\eta\in(0,\infty)$ and ResNets $\Psi_{d,\epsilon}$, $d\in\N$, $\epsilon\in(0,1)$, with at most $\eta d^\eta\epsilon^{-\eta}$ parameters whose realizations approximate the solution in dimension $d$ with an $L^2$-error smaller or equal than $\epsilon$. These results do not address nonlinear dependence on the spatial gradient. Such dependence arises naturally in stochastic optimal control, where optimization over the drift leads to Hamilton--Jacobi--Bellman equations involving the spatial gradient of the value function. It also introduces an additional analytical difficulty: gradient approximation errors enter the nonlinear term, so our approximation argument requires control of both the solution and its spatial gradient. 
In this paper, we extend \cite{Mukhammadiev2026} to semilinear heat equations with globally Lipschitz continuous, \emph{gradient-dependent} nonlinearities. More precisely, we consider the following PDEs  indexed by the spatial dimension $d\in \N$: 
\begin{align}
&
\frac{\partial v^d}{\partial t}(t,x)
+\frac{1}{2}(\Delta v^d)(t,x)+f^d(v^d(t,x), (\nabla_xv^d)(t,x))
=0
\quad 
\forall\, t\in (0,T), x\in \R^d,\label{c36}
\\
&
v^d(T,x)=g^d(x) \quad \forall\, x\in \R^d,\label{c38}
\end{align}
where $f^d\in C(\R^{d+1},\R)$, $d\in \N$, are the nonlinearities of the PDEs and 
$g^d\in C(\R^d,\R)$, $d\in \N$, are the terminal conditions of the PDEs.
Specifically, under the stated assumptions on the input functions, Theorem~\ref{m01} establishes that there exists a  vector-valued ResNet that can approximate in the $L^2$-sense \emph{the solution and its spatial gradient simultaneously}, with a number of parameters   bounded by a polynomial of the dimension and the inverse approximation accuracy.

\section{Setting and main result}
Note that there are many definitions of FNNs and ResNets. The following definitions taken from \cite{Mukhammadiev2026} differ slightly  from, e.g., those from \cite{hutzenthaler2020proof}.
\begin{definition}[FNNs]\label{d01a}
Let
\begin{align}\mathbf{N} = \bigcup_{L \in \mathbb{N}} \bigcup_{\ell_0, \ell_1, \dots, \ell_L \in \mathbb{N}} \left( \prod_{k=1}^L \left( \mathbb{R}^{\ell_k \times \ell_{k-1}} \times \mathbb{R}^{\ell_k} \right) \right).
\end{align} 
For $\theta = ((W_1, B_1), \dots, (W_L, B_L)) \in \times_{k=1}^L (\mathbb{R}^{\ell_k \times \ell_{k-1}} \times \mathbb{R}^{\ell_k}) \subseteq \mathbf{N}$ define the depth $\mathcal{L}(\theta) = L$, 
the input/output dimensions $\mathcal{I}(\theta) = \ell_0$, $\mathcal{O}(\theta) = \ell_L$
the maximum dimension $\maxdim (\theta)=\max_{k\in [0,L]\cap\Z}\ell_k$, and the number of parameters $\mathcal{P}(\theta) = \sum_{k=1}^L \ell_k (\ell_{k-1} + 1).$ 
Given an activation function $a \in C(\mathbb{R}, \mathbb{R})$ we write 
$\mathcal{M}_a$
for its componentwise action, i.e., for all
$n\in \N$, $y_1, \dots, y_n\in \R$ we have that
$\mathcal{M}_a(y_1, \dots, y_n) := (a(y_1), \dots, a(y_n))$. Furthermore, the realization function $\mathcal{R}_a(\theta) \in C(\mathbb{R}^{\ell_0}, \mathbb{R}^{\ell_L})$ of $\theta$ is defined as follows:
define $x_k := \mathcal{M}_a(W_k x_{k-1} + B_k)$ for $k \in \mathbb{N} \cap (0, L)$ recursively from $x_0 \in \mathbb{R}^{\ell_0}$. Then define $(\mathcal{R}_a\theta)(x_0) = W_L x_{L-1} + B_L$.
\end{definition}

\begin{definition}[ResNets]\label{d02a}Recall the notation introduced in Definition~\ref{d01a}. Then for $n \in \mathbb{N}$ define\begin{align}
\mathcal{N}_n = \bigcup_{(d_0, \dots, d_n) \in \mathbb{N}^{n+1}} \left\{ (\Gamma_1, \theta_1, \dots, \Gamma_n, \theta_n) \colon\begin{aligned}&
 \forall\,k\in [1,n]\cap\Z\colon \\&\theta_k \in \mathbf{N}, \mathcal{I}(\theta_k) = d_{k-1}, \mathcal{O}(\theta_k) = d_k, \Gamma_k \in \mathbb{R}^{d_k \times d_{k-1}} 
\end{aligned}
\right\}.
\end{align}
We call $\mathcal{N} = \bigcup_{n \in \mathbb{N}} \mathcal{N}_n$ the set of ResNets.
Given a ResNet $\Theta = (\Gamma_1, \theta_1, \dots, \Gamma_n, \theta_n) \in \mathcal{N}$, we call $\theta_1, \dots, \theta_n$ its {residual branches}, $\Gamma_1, \dots, \Gamma_n$ its {shortcut (skip-connection) matrices}, and $(\Gamma_i, \theta_i)$, $i \in \{1, \dots, n\}$, its {residual blocks} and we define its total {length} as $\depthRes(\Theta) = \sum_{i=1}^{n}\depth(\theta_i)$, its input and output dimensions as $\mathcal{I}(\Theta) = d_0$,
 and $\mathcal{O}(\Theta) = d_n$,  
its maximum dimension as
$\maxdimRes (\Theta)= \max \{\max_{i\in [1,n]\cap\Z}\maxdim(\theta_i) ,\max_{k\in [0,n]\cap\Z}d_k\}$
and its {parameter count} as
$\mathfrak{P}(\Theta) = \sum_{i=1}^n (\mathcal{P}(\theta_i) + d_i d_{i-1}).$ Given  $a \in C(\mathbb{R}, \mathbb{R})$, $n \in \mathbb{N}$, and $\Theta = (\Gamma_i, \theta_i)_{i=1}^n \in \mathcal{N}$ we define its realization $\mathfrak{R}_a(\Theta)$ to be the map $\mathbb{R}^{\mathcal{I}(\theta_1)} \ni x_0 \mapsto x_n \in \mathbb{R}^{\mathcal{O}(\theta_n)}$ defined by the recurrence
$
\forall i \in [1,n]\cap\Z\colon
x_i = \Gamma_i x_{i-1} + (\mathcal{R}_a \theta_i)(x_{i-1}).$
\end{definition}


\begin{remark}\label{r01}Under the same notations as in Definitions~\ref{d01a} and~\ref{d02a} for every $\theta\in \bfN$ we have that
$\mathcal{P}(\theta)\leq 2\depth(\theta)\maxdim^2 (\theta)$ and thus for every $\Theta\in \mathcal{N}$ we have that
\begin{align}
\mathfrak{P}(\Theta) = \sum_{i=1}^n (\mathcal{P}(\theta_i) + d_i d_{i-1})
\leq \sum_{i=1}^{n}2\depth(\theta_i)(\maxdim^2 (\theta_i)+ \maxdimRes^2 (\Theta))\leq 4\depthRes(\Theta)\maxdimRes ^2(\Theta).
\end{align}
\end{remark}
We introduce the setting for the main result, see Setting~\ref{s24} below. 
\begin{setting}[Properties of the approximating functions]\label{s24}
Recall Definitions \ref{d01a} and \ref{d02a}.
 Let $T\in (0,\infty)$, $\beta,c\in[2,\infty) $, $q\in [1,2)$. For every $d\in \N$ let $L_i^d\in \R$, $i\in [0,d]\cap\Z$, satisfy that
$\sum_{i=0}^{d}L_i^d\leq c$.
For every $d\in \N$
let
 $\Lambda^d=(\Lambda^d_{\nu})_{\nu\in [0,d]\cap\Z}\colon [0,T]\to \R^{1+d}$ be the mapping which satisfies for all $t\in [0,T]$ that $\Lambda^d(t)=(1,\sqrt{t},\ldots,\sqrt{t})$. 
For every $d\in \N$ let $\pr^d=(\pr^d_\nu)_{\nu\in [0,d]\cap\Z}\colon \R^{d+1}\to\R$ be the projections, i.e.,
for all 
$w=(w_\nu)_{\nu\in [0,d]\cap\Z}$,
$i\in [0,d]\cap\Z$ we have that
$\pr^d_i(w)=w_i$. 
For every $d\in \N$ let
$g^d\in C(\R^d,\R)$, 
$f^d\in C(\R^{d+1},\R)$ be the input functions.
For every $d\in \N$, $\varepsilon\in (0,1)$ let 
$g^d_\varepsilon\in C(\R^d,\R)$, 
$f^d_\varepsilon\in C(\R^{d+1},\R)$.
Suppose that the functions 
$f^d_\varepsilon, g^d_\varepsilon$ approximate the input functions
$f^d, g^d$ in the sense that
 for all 
$\varepsilon\in (0,1)$,
$d\in \N$,  $x\in  \R^d$, $w\in \R^{d+1}$ we have that
\begin{align}
\left\lvert
{f}_\varepsilon^d(w)-f^d(w)\right\rvert\leq \frac{\varepsilon cd^c}{T}\left(1+\sum_{\nu=0}^{d}(\Lambda_\nu^d(T))^q\left\lvert\pr_\nu^d(w)\right\rvert^q\right),\label{k03b}
\end{align}
\begin{align}\label{k04b}
\left\lvert
g^d(x)-{g}^d_\varepsilon(x)\right\rvert\leq \varepsilon cd^c(d^c+\lVert x\rVert^2)^\beta.
\end{align}
In addition, suppose that the approximating functions $f^d_\varepsilon$, $g^d_\varepsilon$ satisfy Lipschitz and linear growth conditions in the sense that for all 
$\varepsilon\in (0,1)$,
$d\in \N$,  $x,y\in \R^d$, $w_1,w_2\in \R^{d+1}$ we have that
\begin{align}\label{b04bb}
\lvert g_\varepsilon^d(x)\rvert+\lvert Tf^d_\varepsilon(0)\rvert\leq c(d^c+\lVert x\rVert^2)^\frac{1}{2},
\end{align}
\begin{align}
\lvert
f_\varepsilon^d(w_1)-f_\varepsilon^d(w_2)\rvert\leq \sum_{\nu=0}^{d}\left[
L_\nu^d\Lambda_\nu^d(T)
\lvert\pr_\nu^d(w_1-w_2) \rvert\right]
,\label{c01bb}
\end{align}
\begin{align}
\lvert
g^d_\varepsilon(x)-g^d_\varepsilon(y)\rvert
\leq cd^c
\frac{\lVert x-y\rVert}{\sqrt{T}}.\label{b19b}
\end{align}
\end{setting}

We highlight that Setting~\ref{s24} above ensures the existence and uniqueness of  viscosity solutions of the PDEs in \eqref{c36}--\eqref{c38}.


\begin{theorem}
[Existence and uniqueness of the solutions of semilinear heat equations with \emph{gradient-dependent} nonlinearities --{\cite[Theorem 1.2 (i)]{neufeld2024rectified} and \cite[Theorem~3.3]{NW2023}}]\label{k36}Assume Setting~\ref{s24}. Then for all $d\in \N$ there exists a unique continuous function $u^d\colon [0,T)\times \R^d\to \R^{d+1}$ such that $v^d:=\pr_0^d(u^d)$ is the unique viscosity solution to the  
semilinear heat equation \eqref{c36} with terminal condition \eqref{c38}
 with the properties that
\begin{align}
\nabla_xv^d=(\pr^d_1(u^d), \pr^d_2(u^d),\ldots, \pr^d_d(u^d))
\end{align}
and
\begin{align}
\max_{\nu\in [0,d]\cap\Z}\sup_{\tau\in [0,T), \xi\in \R^d}
\left[\Lambda^d_\nu(T-\tau)\frac{\lvert\pr^d_\nu(u^d(\tau,\xi))\rvert}{(1+\lVert \xi\rVert^2)^\frac{1}{2}}\right]<\infty.
\end{align}
\end{theorem}

Now, we are in a position to formulate our main result, Theorem~\ref{m01} below. It states that, roughly speaking, if ResNets are capable of approximating the terminal condition and the
nonlinearity in \eqref{c36}--\eqref{c38}  without  curse of dimensionality, then they are also capable of 
approximating the solution of \eqref{c36}--\eqref{c38} without  curse of dimensionality. 

\begin{theorem}[Main result]\label{m01}Assume Setting~\ref{s24}. For every $d\in \N$ let $u^d$ be the functions in Theorem~\ref{k36}, i.e, for every $d\in \N$ we have that $u^d=(v^d, \nabla v^d)$ where $v^d$ is the solution of the PDE \eqref{c36}--\eqref{c38}.
Let $a\in C(\R,\R)$ be an activation function.
Assume that the approximating functions $f^d_\varepsilon,g^d_\varepsilon$ can be represented by ResNets without curse of dimensionality in the sense that for all $\varepsilon\in (0,1)$, $d\in \N$ we have that 
\begin{align}
f^d_\varepsilon,g_\varepsilon^d\in \mathfrak{R}_a(\{\varphi\in \mathcal{N}\colon
\mathfrak{P}(\varphi)\leq c d^c\varepsilon^{-c}
\}).\label{d04}
\end{align}
Then ResNets are capable of approximating $u^d$, $d\in \N$, without curse of dimensionality in the sense that there exist $\eta\in (0,\infty)$,
$(\Psi_{d,\epsilon})_{d\in \N,\epsilon\in (0,1)}\subseteq \mathcal{N}$
such that for all $d\in \N$, $\epsilon\in (0,1)$ we have that $\mathfrak{R}_a(\Psi_{d,\epsilon})\in C(\R^d,\R^{d+1})$, $ \mathfrak{P}(\Psi_{d,\epsilon})\leq \eta d^\eta\epsilon^{-\eta}$, and
\begin{align}
\left(\int_{[0,1]^d}\sum_{\nu=0}^{d}
\left\lvert\Lambda^d_\nu(T)
\pr^d_\nu\!\left(
(\mathfrak{R}_a(\Psi_{d,\epsilon}))(x)
-u^d(0,x)\right)
\right\rvert^2dx
\right)^\frac{1}{2}
\leq \epsilon.
\end{align}
\end{theorem}

The proof of Theorem~\ref{m01} combines existing error estimates for full history recursive multilevel Picard (MLP) approximations with a perturbation argument and a ResNet representation result. We first replace the terminal condition and the nonlinearity by their neural network approximations. The perturbation estimate in \cite[Proposition~3.1]{neufeld2024rectified} controls the resulting error in the solution and its spatial gradient, while the MLP estimates in \cite{HJK2022,neufeld2023multilevel} control the approximation error for the perturbed solution and its spatial gradient. Proposition~\ref{p13} provides the representation result: each  realization of the resulting vector-valued MLP approximation can be represented exactly by a ResNet with explicit bounds on its total length and maximum dimension. Choosing the approximation tolerances and MLP parameters appropriately, and selecting a suitable deterministic realization, then yields the polynomial parameter bound in Theorem~\ref{m01}.
The use of these MLP estimates explains the role of the weighted coordinatewise Lipschitz condition \eqref{c01bb}, together with the dimension-independent bound $\sum_{i=0}^d L_i^d\leq c$. These assumptions provide the uniform control of the nonlinearity required by the error analysis; compare condition~(1) and the bound $\sum_{i=1}^d L_{d,i}\leq\lambda$ in \cite[Theorem~1.1]{HJK2022}. The importance of this control is illustrated by \cite{Hutzenthaler2025}, which provides an example outside this setting for which MLP approximations suffer from the curse of dimensionality.
The representation argument implements sums through sequential accumulation. To illustrate the construction, let $f,g\colon\R^p\to\R^q$ and define $F,G\colon\R^{p+q}\to\R^{p+q}$ by
$F(x,s)=(x,s+f(x))$,
$G(x,s)=(x,s+g(x))$,
$x\in\R^p,\ s\in\R^q$.
These maps preserve the input $x$ and update a vector-valued accumulator $s$. Since
$(G\circ F)(x,0)=(x,f(x)+g(x))$,
initializing the accumulator at zero and projecting onto its final value realizes the sum $f+g$. We show that $F$ and $G$ can themselves be represented by ResNets whenever $f$ and $g$ can.
This construction extends the scalar accumulator approach of \cite{Mukhammadiev2026} to vector-valued outputs, as required for the joint approximation of the solution and its spatial gradient. Its underlying lifting argument generalizes \cite[Lemma~2.5]{Mukhammadiev2026} to several additional coordinates. As in the scalar construction, sequential accumulation allows the summand networks to have different depths and widths without first extending them into a common depth. For the resulting vector-valued construction, we establish additive bounds on the total length, defined as the sum of the depths of the residual branches. The maximum dimension is bounded by $p+q$ plus the largest maximum dimension among the summand networks. These estimates provide the network size bounds required for the recursive MLP representation in Proposition~\ref{p13}.
The auxiliary results are organized accordingly. Lemma~\ref{p04} recalls the composition rule for ResNets, and Lemmas~\ref{p01} and~\ref{p02} establish the coordinate-preserving lifts for FNNs and ResNets, respectively. Lemma~\ref{p03} constructs the accumulator maps, and Lemma~\ref{p10} uses them to represent finite linear combinations of ResNet realizations. These constructions yield the MLP representation and size bounds in Proposition~\ref{p13}. The proof of Theorem~\ref{m01} follows immediately afterward.

\begin{remark}
In \cite[Theorem 1.2]{neufeld2024rectified}, the authors show that, under suitable assumptions, polynomial approximation complexity of the terminal condition and nonlinearity by ReLU feedforward neural networks transfers to the joint approximation of the solution of semilinear heat equations with gradient-dependent nonlinearities and its spatial gradient. Theorem 2.6 considers the same PDE setting and approximation target, with the same $L^2$-error criterion. Its proof also uses the perturbation estimate \cite[Proposition 3.1]{neufeld2024rectified} and existing multilevel Picard error estimates.

The distinction lies in the network assumptions and the representation argument. Whereas \cite{neufeld2024rectified} considers ReLU feedforward networks, Theorem 2.6 allows any fixed continuous activation function, provided that the data admit residual-network approximations with this activation satisfying \eqref{k03b}--\eqref{b19b} and \eqref{d04}. The resulting approximations of the solution and its spatial gradient use the same activation function. Shortcut connections preserve the required coordinates directly, without requiring feedforward subnetworks that realize the identity at prescribed depths.
The corresponding construction is developed in Lemmas~\ref{p01}--\ref{p10} and Proposition~ \ref{p13}.

Coordinate-preserving lifts and vector-valued accumulators combine residual networks of different depths and widths without first extending them to a common depth. Lemma~\ref{p10} bounds the total length by the sum of the lengths of the constituent networks, together with an explicit overhead, while controlling the maximum dimension by the largest maximum dimension among these networks and the dimensions of the input and accumulator. Proposition~\ref{p13} applies these operations to obtain exact residual-network representations of the vector-valued multilevel Picard approximations. The resulting length and dimension bounds, combined with the analytical estimates, yield the polynomial parameter bound in Theorem~\ref{m01}.
\end{remark}

\section{Proofs}\label{s03}
Throughout the proof we use Definitions \ref{d01a} and \ref{d02a}. Furthermore, for $d\in \N$ we denote by $\mathrm{Id}_d$ the $d$-dimensional identity matrix.

\begin{lemma}[Composition of ResNets]\label{p04}
Let $a \in C(\mathbb{R},\mathbb{R})$, $m, n \in \mathbb{N}$, and let $\Theta_1 = (\Gamma_1^1, \theta_1^1, \dots, \Gamma_n^1, \theta_n^1)$ and $\Theta_2 = (\Gamma_1^2, \theta_1^2, \dots, \Gamma_m^2, \theta_m^2)$ be ResNets with $\mathcal{O}(\theta_n^1) = \mathcal{I}(\theta_1^2)$. We define their composition by concatenation
$\Theta_2 * \Theta_1 = (\Gamma_1^1, \theta_1^1, \dots, \Gamma_n^1, \theta_n^1, \Gamma_1^2, \theta_1^2, \dots, \Gamma_m^2, \theta_m^2) \in \mathcal{N}.$
Then
\begin{enumerate}[(i)]
\item\label{p06} we have that $ \mathfrak{R}_a(\Theta_2 * \Theta_1) = \mathfrak{R}_a(\Theta_2) \circ \mathfrak{R}_a(\Theta_1) $, 
\item\label{p07} we have that $ \maxdimRes (\Theta_2 * \Theta_1 )= \max \{\maxdimRes (\Theta_1),\maxdimRes (\Theta_2)\}$, and
\item \label{p08}we have that $ \depthRes (\Theta_2 * \Theta_1 )= \depthRes (\Theta_1)+\depthRes (\Theta_2)$.
\end{enumerate}
\end{lemma}  
\begin{proof}[Proof of Lemma~\ref{p04}]For \eqref{p06} see
\cite[Lemma~2.4]{Mukhammadiev2026}. Next, \eqref{p07} and \eqref{p08} follow directly from the definition of the composition.
\end{proof}

\begin{lemma}[Many-coordinate lift for FNNs]\label{p01}
Let $a\in C(\R,\R)$, 
$d_1,d_2,d_3\in \N$,
$\theta\in \mathbf{N}$ satisfy that $\mathcal{R}_a\theta\in C(\R^{d_1},\R^{d_2})$. Then\begin{enumerate}[(i)]
\item  \label{p01a}there exists $\tilde{\theta}\in \mathbf{N} $ which satisfies  for all $x\in \R^{d_1}$, $w\in \R^{d_3}$  that $\mathcal{R}_{a}\tilde{\theta}\in C(\R^{d_1+d_3}, \R^{d_2+d_3})$, $(\mathcal{R}_a\tilde{\theta}) (x,w)= ((\mathcal{R}_a\theta)(x),0)$,  $\depth(\theta)=\depth(\tilde{\theta})$, and $\maxdim(\tilde{\theta})\leq d_3+ \maxdim(\theta)  $, and
\item\label{p01b}  there exists $\theta'\in \mathbf{N} $ which satisfies for all $x\in \R^{d_1}$, $w\in \R^{d_3}$ that $\mathcal{R}_{a}\theta'\in C(\R^{d_3+d_1}, \R^{d_3+d_2})$, $(\mathcal{R}_a\theta') (w,x)= (0,(\mathcal{R}_a\theta)(x))$,  $\depth(\theta)=\depth(\theta')$, and $\maxdim(\theta')\leq d_3+ \maxdim(\theta)  $.
\end{enumerate}
\end{lemma}
\begin{proof}
[Proof of Lemma~\ref{p01}]If $\theta $ has depth one, i.e., $\theta=(W_1,B_1)$ for some $W_1\in \R^{d_2\times d_1}$, $B_1\in \R^{d_2}$ we define
$\tilde{\theta}= (\tilde{W}_1,\tilde{B_1})$ where
\begin{align}
\tilde{W}_1=
\begin{pmatrix}
W_1&0\\
	0&0\\
\end{pmatrix}\in \R^{(d_2+d_3)\times (d_1+d_3)}
,\quad 
\tilde{B_1}=\begin{pmatrix}
B_1\\
0
\end{pmatrix}\in \R^{d_2+d_3}.\label{p01c}
\end{align}
Then
\begin{align}
(\mathcal{R}_a\tilde{\theta})(x,w)= \tilde{W}_1\begin{pmatrix}
x\\w
\end{pmatrix}+\tilde{B}_1= 
\begin{pmatrix}
W_1&0\\
	0&0\\
\end{pmatrix}
\begin{pmatrix}
x\\w
\end{pmatrix}+
\begin{pmatrix}
B_1\\
0
\end{pmatrix}= \begin{pmatrix}
W_1x+B_1\\0
\end{pmatrix}=
\begin{pmatrix}
(\mathcal{R}_a\theta)(x)\\0
\end{pmatrix}.
\end{align}
In this case $\depth(\theta)=\depth(\tilde{\theta})$ and  $\maxdim(\tilde{\theta})\leq d_3+ \maxdim(\theta)  $.

If 
$\depth(\theta)\geq 2$ we write
$\theta=((W_1,B_1), \ldots,(W_L,B_L))$
for $W_1\in \R^{m\times d_1}$, $B_1\in \R^{m}$, $\dots$, $W_L\in \R^{d_2\times n}$, $B_L\in \R^{d_2}$ for some $m,n\in \N$. We define
$\tilde{\theta}=((\tilde{W}_1,\tilde{B}_1), \ldots,(\tilde{W}_L,\tilde{B}_L))\in \mathbf{N}$
with
\begin{align}
\tilde{W}_1=
\begin{pmatrix}
W_1&0
\end{pmatrix}
\in \R^{m\times (d_1+d_3)},\quad
\tilde{B}_1=B_1,
\end{align}
$\tilde{W}_{i}={W}_i$, $\tilde{B}_i=B_i$ for $i\in [2,L-1]\cap \Z$, and
\begin{align}
\tilde{W}_L=
\begin{pmatrix}
W_L\\0
\end{pmatrix}
\in \R^{(d_2+d_3)\times n},\quad
\tilde{B}_L=\begin{pmatrix}
B_L\\0
\end{pmatrix}\in \R^{d_2+d_3}.\label{p01d}
\end{align}
We calculate $\mathcal{R}_a\tilde{\theta}$ at $\tilde{x}_0=(x_0,w)\in \R^{d_1+d_3}$. 
Let $x_1=\mathcal{M}_a(W_1x_0+B_1)$,
$x_2=\mathcal{M}_a(W_2x_1+B_2)$, $\dots$,
$x_{L-1}=\mathcal{M}_a(W_{L-1}x_{L-2}+B_{L-1})$,
$x_L=W_Lx_{L-1}+B_L$. Then
\begin{align}
\tilde{x}_1=\mathcal{M}_a\!\left(\tilde{W}_1\tilde{x}_0+\tilde{B}_1\right)=
\mathcal{M}_a\!\left(
\begin{pmatrix}
W_1&0
\end{pmatrix}\begin{pmatrix}
x_0\\w
\end{pmatrix}+B_1\right)=\mathcal{M}_a\!\left(W_1x_0+B_1\right)=x_1
\end{align}
$\tilde{x}_2=\mathcal{M}_a(\tilde{W}_2x_1+\tilde{B}_1)=
\mathcal{M}_a({W}_2x_1+{B}_1)=x_2$, $\ldots$,
and analogously $\tilde{x}_{j}={x}_{j}$
for all $j\in [2,L-1]\cap\Z$,
\begin{align}
\tilde{x}_L=\tilde{W}_L\tilde{x}_{L-1}+\tilde{B}_L=
\begin{pmatrix}
W_L\\
0
\end{pmatrix}x_{L-1}+\begin{pmatrix}
B_L\\0
\end{pmatrix}=\begin{pmatrix}
W_Lx_{L-1}+B_L\\0
\end{pmatrix}=
\begin{pmatrix}
x_L\\0
\end{pmatrix}.
\end{align}
From this construction we have
that $\mathcal{R}_{a}\tilde{\theta}\in C(\R^{d_1+d_3}, \R^{d_2+d_3})$, $(\mathcal{R}_a\tilde{\theta}) (x,w)= ((\mathcal{R}_a\theta)(x),0)$, and $\depth(\theta)=\depth(\tilde{\theta})=L$.
Also from this construction we have that $\maxdim(\tilde{\theta})\leq d_3+ \maxdim(\theta)  $. This proves \eqref{p01a}. The proof of \eqref{p01b} is similar to the proof of \eqref{p01a} up to a permutation of coordinates.
\end{proof}

\begin{lemma}
[Many-coordinate lift for ResNet]\label{p02}
Let $a\in C(\R,\R)$, 
$d_1,d_2,d_3\in \N$,
$\Theta\in \mathcal{N}$ satisfy that $\mathfrak{R}_a\Theta\in C(\R^{d_1},\R^{d_2})$. Then \begin{enumerate}[(i)]

\item \label{p02a}there exists $\tilde{\Theta}\in \mathcal{N} $ which satisfies for all $x\in \R^{d_1}$, $w\in \R^{d_3}$  that $\mathfrak{R}_{a}\tilde{\Theta}\in C(\R^{d_1+d_3}, \R^{d_2+d_3})$, $(\mathfrak{R}_a\tilde{\Theta}) (x,w)= ((\mathfrak{R}_a\Theta)(x),w)$,  $\depthRes(\Theta)=\depthRes(\tilde{\Theta})$, and $\maxdimRes(\tilde{\Theta})\leq d_3+ \maxdimRes(\Theta)  $, and
\item \label{p02b}there exists $\Theta'\in \mathcal{N} $ which satisfies for all $x\in \R^{d_1}$, $w\in \R^{d_3}$  that $\mathfrak{R}_{a}\Theta'\in C(\R^{d_3+d_1}, \R^{d_3+d_2})$, $(\mathfrak{R}_a\Theta') (w,x)= (w,(\mathfrak{R}_a\Theta)(x))$,  $\depthRes(\Theta)=\depthRes(\Theta')$, and $\maxdimRes(\Theta')\leq d_3+ \maxdimRes(\Theta)  $.

\end{enumerate}

\end{lemma}
\begin{proof}[Proof of Lemma~\ref{p02}]
We write $\Theta=(\Gamma_1, \theta_1, \dots, \Gamma_n, \theta_n) $ for some $n\in \N$
such that for all $k\in [1,n]\cap\Z$ we have that
$
\theta_k \in \mathbf{N}$, $\mathcal{I}(\theta_k) = \ell_{k-1}$, $\mathcal{O}(\theta_k) = \ell_k$,
$ \Gamma_k \in \mathbb{R}^{\ell_k \times \ell_{k-1}} $.
Next, 
for $k\in [1,n]\cap\Z$ let
\begin{align}
\tilde{\Gamma}_k =\begin{pmatrix}
\Gamma_k &0\\
0& \mathrm{Id}_{d_3}
\end{pmatrix} \in \R^{(\ell_k+d_3)\times (\ell_{k-1}+d_3)}.
\end{align}
Furthermore, Lemma~\ref{p01} shows that for all $k\in [1,n]\cap \Z$ there exists $\tilde{\theta}_k\in \mathbf{N}$ which satisfies
for all $x\in \R^{\ell_{k-1}}$, $w\in \R^{d_3}$  that $\mathcal{R}_a\tilde{\theta}_k\in C(\R^{\ell_{k-1}+d_3},\R^{\ell_k+d_3})$, $\depth(\tilde{\theta}_k)=\depth(\theta_k)$, 
$\maxdim(\tilde{\theta}_k)\leq \maxdim(\theta_k)+d_3$,
and 
$(\mathcal{R}_a\tilde{\theta}_k)(x,w)= ((\mathcal{R}_a\theta_k)(x), 0)$. Define $\tilde{\Theta}= (\tilde{\Gamma}_1,\tilde{\theta}_1,\dots,\tilde{\Gamma}_n,\tilde{\theta}_n)$. To calculate $\mathfrak{R}_a\tilde{\Theta}$ at $\tilde{x}_0=(x_0,w)\in \R^{\ell_0}\times \R^{d_3}$ we define 
$x_1={\Gamma}_1 {x}_0+ (\mathcal{R}_a{\theta}_1)({x}_0)$, $\ldots$, 
$x_n={\Gamma}_n {x}_{n-1}+ (\mathcal{R}_a{\theta}_n)({x}_{n-1})$. Next, we consider the recurrence
\begin{align}
\tilde{x}_1&= \tilde{\Gamma}_1 \tilde{x}_0+ (\mathcal{R}_a\tilde{\theta}_1)(\tilde{x}_0)
=\begin{pmatrix}
\Gamma_1&0\\0&\mathrm{Id}_{d_3}
\end{pmatrix}
\begin{pmatrix}
x_0\\w
\end{pmatrix}+\begin{pmatrix}
(\mathcal{R}_a{\theta}_1)({x}_0)\\0
\end{pmatrix}\nonumber\\
&
=\begin{pmatrix}
\Gamma_1 x_0+(\mathcal{R}_a{\theta}_1)({x}_0)\\w
\end{pmatrix}
=\begin{pmatrix}
x_1\\w
\end{pmatrix},\ldots
\end{align}
\begin{align}
\tilde{x}_n&= \tilde{\Gamma}_n \tilde{x}_{n-1}+ (\mathcal{R}_a\tilde{\theta}_n)(\tilde{x}_{n-1})
=\begin{pmatrix}
\Gamma_n&0\\0&\mathrm{Id}_{d_3}
\end{pmatrix}
\begin{pmatrix}
x_{n-1}\\w
\end{pmatrix}+\begin{pmatrix}
(\mathcal{R}_a{\theta}_n)({x}_{n-1})\\0
\end{pmatrix}\nonumber\\
&
=\begin{pmatrix}
\Gamma_n x_{n-1}+(\mathcal{R}_a{\theta}_n)({x}_{n-1})\\w
\end{pmatrix}
=\begin{pmatrix}
x_n\\w
\end{pmatrix},\ldots,
\end{align} This shows 
that
$(\mathfrak{R}_a\tilde{\Theta})\in C(\R^{d_1+d_3},\R^{d_2+d_3}) $ and
$(\mathfrak{R}_a\tilde{\Theta})(x_0,w)=((\mathfrak{R}_a\Theta)(x_0),w)$. 
From the above construction $\depthRes(\Theta)=
\sum_{i=1}^{n}\depth(\theta_i)=
\sum_{i=1}^{n}\depth(\tilde{\theta}_i)=
\depthRes(\tilde{\Theta})$ and
\begin{align}
\maxdimRes (\tilde{\Theta})&= \max\!\left \{\max_{i\in [1,n]\cap\Z}\maxdim(\tilde{\theta}_i) ,\max_{k\in [0,n]\cap\Z}(\ell_k+d_3)\right\}\nonumber\\
&\leq 
\max \!\left\{d_3+\max_{i\in [1,n]\cap\Z}\maxdim({\theta}_i) ,d_3+\max_{k\in [0,n]\cap\Z}(\ell_k)\right\}\nonumber\\
&=d_3+\maxdimRes ({\Theta}).
\end{align}This proves \eqref{p02a}. The proof of \eqref{p02b} is similar to the proof of \eqref{p02a} up to a permutation of coordinates.
The proof of Lemma~\ref{p02} is thus completed.
\end{proof}

\begin{lemma}[Atomic accumulator blocks]\label{p03}
Let
$a\in C(\R,\R)$, $d_1,d_2\in \N$, $h\in\R$,
$\Theta\in \mathcal{N}$ satisfy that $\mathfrak{R}_a\Theta\in C(\R^{d_1},\R^{d_2})$.
Then there exists $\tilde{\Theta}\in\mathcal{N}$ which satisfy  for all $x\in \R^{d_1}$, $s\in \R^{d_2}$  that
$\mathcal{R}_a\tilde{\Theta}\in C(\R^{d_1+d_2},\R^{d_1+d_2})$,
$\depthRes(\tilde{\Theta})= \depthRes({\Theta})+2$,
$\maxdimRes (\tilde{\Theta})\leq d_1+d_2+\maxdimRes ({\Theta})$
and
$(\mathfrak{R}_a\tilde{\Theta})(x,s)= 
(x, s+h(\mathfrak{R}_a\Theta)(x)  )
$. 
\end{lemma}
\begin{proof}
[Proof of Lemma~\ref{p03}]Let $\Theta^{(1)}\in \mathcal{N}$ satisfy
$\Theta^{(1)}= (\Gamma^{(1)}_1,\theta^{(1)}_1)$ where $\theta^{(1)}_1=(W_1^{(1)},B_1^{(1)})$,
\begin{align}
\Gamma_1^{(1)} = \begin{pmatrix} \mathrm{Id}_{d_1} & 0 \\ 0 & \mathrm{Id}_{d_2} \\ \mathrm{Id}_{d_1} & 0 \end{pmatrix}
,
\quad W_1^{(1)}=0\in \R^{(2d_1+d_2)\times (d_1+d_2)}, \quad B^{(1)}_1=0\in\R^{2d_1+d_2}.
\end{align}
Then for all $x\in \R^{d_1}$, $s\in \R^{d_2}$ we have that
\begin{align}
(\mathfrak{R}_a\Theta^{(1)})(x,s)=
\Gamma^{(1)}_1\begin{pmatrix}
x\\s
\end{pmatrix}+0
=
\begin{pmatrix} \mathrm{Id}_{d_1} & 0 \\ 0 & \mathrm{Id}_{d_2} \\ \mathrm{Id}_{d_1} & 0 \end{pmatrix}
\begin{pmatrix}
x\\s
\end{pmatrix}=
\begin{pmatrix}
x\\s\\x
\end{pmatrix}.
\end{align}
Next, Lemma~\ref{p02} shows that
there exists $\Theta^{(2)}\in \mathcal{N}$
such that for all
$x,y\in \R^{d_1}$, $s\in \R^{d_2}$ we have that
$\mathcal{R}_a\Theta^{(2)}\in C(\R^{d_1}\times \R^{d_2}\times \R^{d_1}, \R^{d_1}\times \R^{d_2}\times \R^{d_2})$,
\begin{align}
(\mathfrak{R}_a\Theta^{(2)})\left(
\begin{pmatrix}
x\\s\\y
\end{pmatrix}
\right)=
\begin{pmatrix}
x\\s\\ (\mathfrak{R}_a(\Theta))(y)
\end{pmatrix},
\end{align} 
$\depthRes(\Theta^{(2)})= \depthRes(\Theta)$, and 
\begin{align}\label{p09}
\maxdimRes(\Theta^{(2)})\leq d_1+d_2+\maxdimRes(\Theta).
\end{align}Next,
let $\Theta^{{(3)}}\in \mathcal{N}$ satisfy
$\Theta^{{(3)}}= (\Gamma^{{(3)}}_1,\theta^{{(3)}}_1)$ where $\theta^{{(3)}}_1=(W_1^{{(3)}},B_1^{{(3)}})$,
\begin{align}
\Gamma^{(3)}_1 = \begin{pmatrix} \mathrm{Id}_{d_1} & 0 & 0 \\ 0 & \mathrm{Id}_{d_2} & h\mathrm{Id}_{d_2} \end{pmatrix},\quad 
W_1^{(3)}=0\in \R^{(d_1+d_2)\times(d_1+2d_2)}
,\quad B_1^{(3)}=0\in  \R^{(d_1+d_2)}.
\end{align}
Then for all $x\in \R^{d_1}$, $s,r\in \R^{d_2}$
we have that
\begin{align}
(\mathfrak{R}_a\Theta^{(3)})
\left(\begin{pmatrix}
x\\s\\ r
\end{pmatrix}\right)=\Gamma^{(3)}_1\begin{pmatrix}
x\\s\\ r
\end{pmatrix}+0=
\begin{pmatrix} \mathrm{Id}_{d_1} & 0 & 0 \\ 0 & \mathrm{Id}_{d_2} & h\mathrm{Id}_{d_2} \end{pmatrix}\begin{pmatrix}
x\\s\\ r
\end{pmatrix}=\begin{pmatrix}
x\\s+hr
\end{pmatrix}
\end{align}
Now, let $\tilde{\Theta}= \Theta^{(3)}* \Theta^{(2)}* \Theta^{(1)}$ where $*$ has been defined in Lemma~\ref{p04}. Then by Lemma~\ref{p04}, for
all $x\in \R^{d_1}$, $s\in \R^{d_2}$ we have that
\begin{align}
(
\mathfrak{R}_a\tilde{\Theta})
\left(\begin{pmatrix}
x\\s
\end{pmatrix}
\right)&=((\mathfrak{R}_a\Theta^{(3)})\circ(\mathfrak{R}_a\Theta^{(2)})\circ(\mathfrak{R}_a\Theta^{(1)}))
\left(\begin{pmatrix}
x\\s
\end{pmatrix}
\right)
=((\mathfrak{R}_a\Theta^{(3)})\circ(\mathfrak{R}_a\Theta^{(2)}))\begin{pmatrix}
x\\s\\x
\end{pmatrix}\nonumber\\
&=(\mathfrak{R}_a\Theta^{(3)})\begin{pmatrix}
x\\s\\ (\mathfrak{R}_a(\Theta))(x)
\end{pmatrix}
= \begin{pmatrix}
x\\s+h(\mathfrak{R}_a(\Theta))(x)
\end{pmatrix},
\end{align} 
\begin{align}
\depthRes(\tilde{\Theta})= \sum_{i=1}^3\depthRes(\Theta^{(i)})=1+\depthRes(\Theta^{(2)})+1,
\end{align} and
\begin{align}
\maxdimRes (\tilde{\Theta})=\max_{i\in \{1,2,3\}}\maxdimRes (\Theta^{(i)})
\leq \max\{2d_1+d_2, d_1+d_2+\maxdimRes(\Theta),d_1+2d_2\} \leq d_1+d_2+\maxdimRes (\Theta)
\end{align}
(recall that $\max\{d_1,d_2\}\leq \maxdimRes (\Theta)$ by the fact that $\mathfrak{R}_a\Theta\in C(\R^{d_1},\R^{d_2})$).
This completes the proof of Lemma~\ref{p03}.
\end{proof}

\begin{lemma}[Sums of ResNets]\label{p10}
Let 
$a\in C(\R,\R)$,
$n,p,q$, $d_1,d_2,\ldots,d_n, \ell_1,\ell_2,\ldots,\ell_n\in \N$, 
$h_1,h_2,\ldots,h_n\in \R$. For every $i\in[1,n]\cap\Z$ let
$f_i\in \mathfrak{R}_a(\{\theta\in \mathcal{N}\colon\depthRes(\theta)\leq\ell_i,\maxdimRes (\theta)\leq  d_i \})\cap C(\R^{p},\R^q)$. Then
\begin{align}
&\sum_{i=1}^{n}h_if_i\in
\mathfrak{R}_a\!\left(\left\{\Theta\in \mathcal{N}\colon \depthRes(\Theta)\leq \left(\sum_{i=1}^{n}(\ell_i+2)\right)+2,\maxdimRes (\Theta)\leq p+q+\max_{i\in[1,n]\cap\Z}d_i\right\}\right).
\end{align}
\end{lemma}
\begin{proof}
[Proof of Lemma~\ref{p10}]Let 
$\pi\in C(\R^{p+q},\R^q)$, 
$e\in C(\R^p,\R^{p+q})$ satisfy for all $x\in \R^p$, $s\in \R^{q}$ that
$e(x)=(x,0)$ and $\pi(x,s)=s$. 
Let 
$\Theta^e= (\Gamma^e,(W^e_1,B^e_1))$
where $
\Gamma^e = \begin{pmatrix} \mathrm{Id}_p \\ 0 \end{pmatrix} \in \mathbb{R}^{(p+q) \times p}
$,
$W^e_1=0\in \R^{(p+q)\times p}$,
$B^e_1=0\in \R^{p+q}$.
Let 
$\Theta^\pi= (\Gamma^\pi,(W^\pi_1,B^\pi_1))$ where
$\Gamma^\pi = \begin{pmatrix} 0 & \mathrm{Id}_q \end{pmatrix}\in  \mathbb{R}^{q \times (p+q)}$,
$W^\pi_1=0\in \R^{q\times(p+q)}$, 
$B^\pi_1=0\in \R^{q}$. We see that $\mathfrak{R}_a(\Theta^e)=e$ and 
$\mathfrak{R}_a(\Theta^\pi)=\pi$. Thus,
\begin{align}e,\pi\in \mathfrak{R}_a(\{\Theta\in \mathcal{N}\colon \depthRes(\Theta)=1,\maxdimRes (\Theta)=p+q\}).\label{p11}
\end{align}
Next, for every $i\in [1,n]\cap\Z$ let $F_i\in C(\R^{p+q},\R^{p+q})$ satisfy for all $x\in \R^p$, $s\in \R^q$ that
\begin{align}
F_i(x,s)=(x,s+h_if_i(x)).
\end{align}
Then Lemma~\ref{p03} and the assumption that
$\forall\,i\in[1,n]\cap\Z\colon f_i\in \mathfrak{R}_a(\{\theta\in \mathcal{N}\colon\depthRes(\theta)\leq \ell_i,\maxdimRes (\theta)\leq  d_i \})\cap C(\R^{p},\R^q)$
 show for all $i\in [1,n]\cap\Z$ that
\begin{align}\label{p12}
F_i\in \mathfrak{R}_a(\{\theta\in\mathcal{N}\colon 
\depthRes(\theta)\leq \ell_i+2,\maxdimRes (\theta)\leq  p+q+d_i 
\})
\end{align}
Next, by definitions and induction, we have for all $x\in \R^p$ that
\begin{align}
(\pi\circ F_n\circ \cdots\circ F_1\circ e)(x)&=
(\pi\circ F_n\circ \cdots\circ F_1)(x,0)=(\pi\circ F_n\circ \cdots\circ F_2)(x,h_1f_1(x))\nonumber\\
&\quad 
\vdots\nonumber\\
&=\pi\!\left(x,\sum_{i=1}^{n}h_if_i(x)\right)=\sum_{i=1}^{n}h_if_i(x)
\end{align}
Thus, Lemma~\ref{p04}, \eqref{p11}, \eqref{p12}, and the fact that
$p,q\leq\max_{i\in[1,n]\cap\Z}d_i $ (recall the assumption that
$\forall\,i\in[1,n]\cap\Z\colon f_i\in \mathfrak{R}_a(\{\theta\in \mathcal{N}\colon\depthRes(\theta)\leq \ell_i,\maxdimRes (\theta)\leq d_i \})\cap C(\R^{p},\R^q)$) show that
\begin{align}
&\sum_{i=1}^{n}h_if_i=
\pi\circ F_n\circ \cdots\circ F_1\circ e\nonumber\\&\in 
\mathfrak{R}_a\!\left(\left\{\Theta\in \mathcal{N}\colon \depthRes(\Theta)\leq 1+\left(\sum_{i=1}^{n}(\ell_i+2)\right)+1,\maxdimRes (\Theta)\leq p+q+\max_{i\in[1,n]\cap\Z}d_i\right\}\right).
\end{align}This completes the proof of Lemma~\ref{p10}.
\end{proof}

Proposition~\ref{p13} below shows that when the input functions can be represented by ResNets then the corresponding MLP approximations can also be represented by ResNets as well. Furthermore, it gives  bounds on the total length and the maximum dimension of the ResNets that represents the corresponding MLP approximation.
\begin{proposition}[ResNets for MLP approximations]\label{p13}
Let $c,T \in (0, \infty)$, $ m,d \in \mathbb{N}$, $\Theta = \cup_{n \in \mathbb{N}} \mathbb{Z}^n$.
Let $\varrho \colon [0, T]^2 \to \mathbb{R}$ be a function which satisfies for all $t \in [0, T)$, $s \in (t, T)$ that
$
  \varrho(t, s) = \frac{1}{\mathrm{B}(\frac{1}{2}, \frac{1}{2})} \frac{1}{\sqrt{(T - s)(s - t)}}.
$
Let $(\Omega,\mathcal{F}, \P, (\F_t)_{t\in [0,T]})$ be a filtered probability space which satisfies the usual conditions\footnote{Let $T \in [0,\infty)$ and ${\bf \Omega} = (\Omega,\mathcal{F},\P, (\F_t)_{t\in[0,T]})$ be 
	a filtered probability space. We say that ${\bf \Omega}$
	satisfies the usual conditions if and only if 
	$\{ A \subseteq \Omega: \exists N \in \mathcal{F} \text{ with } A \subseteq N \text{ and } \P(N) = 0 \} \subseteq \F_0$ and $\forall \, t\in [0,T) \colon \F_t 
	= \cap_{ s \in (t,T] } \F_s$.}.\ Let $W^\theta \colon [0, T] \times \Omega \to \mathbb{R}^d$, $\theta \in \Theta$, be independent $d$-dimensional  $(\mathbb{F}_t)_{t \in [0, T]}$-Brownian motions. Let $\mathfrak{t}^\theta \colon \Omega \to (0, 1)$, $\theta \in \Theta$, be i.i.d.\ random variables which satisfy for all  $b \in (0, 1)$ that
\begin{equation}
  \mathbb{P}(\mathfrak{t}^0 \leq b) = \frac{1}{\mathrm{B}(\frac{1}{2}, \frac{1}{2})} \int_0^b \frac{dr}{\sqrt{r(1 - r)}}.
\end{equation}
Suppose that the families $(W^\theta)_{\theta \in \Theta}$ and $(\mathfrak{t}^\theta)_{\theta \in \Theta}$ are independent. Let $\mathfrak{T}^\theta \colon [0, T] \times \Omega \to [0, T]$, $\theta \in \Theta$, the random fields which satisfy for all $\theta\in \Theta$, $t \in [0, T)$ that $\mathfrak{T}_t^\theta = t + (T - t)\mathfrak{t}^\theta$. Let $a\in C(\R,\R)$ be an activation function and let $f,g$ be input functions that can be represented by ResNets in the sense that
\begin{align}
f \in  
\mathfrak{R}_a(\{\varphi\in \mathcal{N}\colon \depthRes(\varphi)\leq c,\,\maxdimRes (\varphi)\leq c\})\cap
C( \mathbb{R}^{1+d}, \mathbb{R}),\label{k01}
\end{align} 
\begin{align}\label{k02}
g \in  
\mathfrak{R}_a(\{\varphi\in \mathcal{N}\colon \depthRes(\varphi)\leq c,\,\maxdimRes (\varphi)\leq c\})\cap
C( \mathbb{R}^{d}, \mathbb{R}).
\end{align}
Let $U_{n, m}^\theta \colon [0, T) \times \mathbb{R}^d \times \Omega \to \mathbb{R}^{1+d}$, $n \in \mathbb{Z}$, $\theta \in \Theta$, be MLP approximations in the sense that they satisfy for all 
$\theta \in \Theta$,
$n \in \mathbb{N}$,   $x \in \mathbb{R}^d$, $t \in [0, T)$ that $U_{-1, m}^\theta(t, x) = U_{0, m}^\theta(t, x) = 0$ and
\begin{equation}
  \begin{split}
&
    U_{n,m}^\theta(t, x) = 
\begin{pmatrix}
g(x)\\ 0
\end{pmatrix}
 + \sum_{i=1}^{m^n} \begin{pmatrix}
1\\ \frac{W_T^{(\theta,0,-i)} - W_t^{(\theta,0,-i)}}{T-t}
\end{pmatrix} \frac{\left(g\left(x+W_T^{(\theta,0,-i)} - W_t^{(\theta,0,-i)}\right)-g(x)\right)}{m^n} \\
    & + \sum_{\ell=0}^{n-1} \sum_{i=1}^{m^{n-\ell}} \begin{pmatrix}
1\\ \frac{W_{\mathfrak{T}_t^{(\theta,\ell,i)}}^{(\theta,\ell,i)} - W_t^{(\theta,\ell,i)}}{\mathfrak{T}_t^{(\theta,\ell,i)}-t}
\end{pmatrix} \frac{\left(f\circ U_{\ell,m}^{(\theta,\ell,i)}-\1_{\mathbb{N}}(\ell)f\circ U_{\ell-1,m}^{(\theta,-\ell,i)}\right)
\left(\mathfrak{T}_t^{(\theta,\ell,i)}, x+W_{\mathfrak{T}_t^{(\theta,\ell,i)}}^{(\theta,\ell,i)} - W_t^{(\theta,\ell,i)}\right)}{m^{n-\ell}\varrho(t,\mathfrak{T}_t^{(\theta,\ell,i)})}.
  \end{split}\label{k11}
\end{equation}
Fix and suppress $\omega\in \Omega$. Then for all
$\theta\in \Theta$,
 $t\in [0,T)$
$n\in \N_0$
  we have that
\begin{align}
U^\theta_{n,m}(t,\cdot)\in \mathfrak{R}_a
\left(
\left\{\varphi\in \mathcal{N}\colon \depthRes(\varphi)\leq c(100m)^n,\,
\maxdimRes (\varphi )\leq 2cd(n+1)
\right\}
\right).
\end{align}

\end{proposition}
\begin{proof}[Proof of Proposition~\ref{p13}]We prove by induction. The base case $n=0$ is straightforward as the function 
$(\R^d\ni x\mapsto 0\in \R^{d+1})$
can be represented by ResNets of explicit zero networks of length one and width $d+1$. Let $n\in \N_0$ and suppose that 
 for all
$\ell\in [0,n]\cap\Z$,
 $t\in [0,T)$, $\theta\in \Theta$ we have that
\begin{align}
U^\theta_{\ell,m}(t,\cdot)\in \mathfrak{R}_a
\left(
\left\{\varphi\in \mathcal{N}\colon \depthRes(\varphi)\leq c(100m)^\ell,\,
\maxdimRes (\varphi )\leq 2cd(\ell+1)
\right\}
\right).\label{k05}
\end{align}
First, note that
\eqref{k01} shows that $c\geq d+1$. Next,
note that for all $b\in \R^d$, $\Gamma\in \R^{d+1}$ we have that
\begin{align}\label{k03}
(\R^d\ni x\mapsto b+x \in \R^d)\in \mathfrak{R}_a(\{\varphi\in \mathcal{N}\colon \depthRes(\varphi)=1,\,\maxdimRes (\varphi)=d\})
\end{align}
and
\begin{align}\label{k04}
(\R\ni w\mapsto \Gamma w \in \R^{d+1})\in \mathfrak{R}_a(\{\varphi\in \mathcal{N}\colon \depthRes(\varphi)=1,\,\maxdimRes (\varphi)=d+1\})
\end{align}
This, Lemma~\ref{p04}, \eqref{k02}, and the fact that $c\geq d+1$ show for all $i\in \N$, $\theta\in \Theta$ that
\begin{align}
&\begin{pmatrix}
1\\ \frac{W_T^{(\theta,0,-i)} - W_t^{(\theta,0,-i)}}{T-t}
\end{pmatrix} \frac{g\left(\cdot+W_T^{(\theta,0,-i)} - W_t^{(\theta,0,-i)}\right)}{m^{n+1}}\nonumber\\
&
\in\mathfrak{R}_a\left(\left\{
\varphi\in \mathcal{N}\colon \depthRes(\varphi)\leq 1+c+1,\,
\maxdimRes (\varphi)\leq \max\{d+1,c\}
\right\}\right)
\nonumber\\
&
\in\mathfrak{R}_a\left(\left\{
\varphi\in \mathcal{N}\colon \depthRes(\varphi)\leq c+2,\,
\maxdimRes (\varphi)\leq c
\right\}\right)\label{k08}
\end{align} Similarly,
\begin{align}
&\begin{pmatrix}
0\\ \frac{W_T^{(\theta,0,-i)} - W_t^{(\theta,0,-i)}}{T-t}
\end{pmatrix} \frac{g}{m^{n+1}}
\in\mathfrak{R}_a\left(\left\{
\varphi\in \mathcal{N}\colon \depthRes(\varphi)\leq c+2,\,
\maxdimRes (\varphi)\leq c
\right\}\right).
\end{align}
Next, 
Lemma~\ref{p04},
\eqref{k05}--\eqref{k04}, and the fact that $c\geq d+1$ show for all
$\theta\in \Theta$, $t\in [0,T)$,
$\ell\in [0,n]\cap\Z$, $i\in \N$ 
 that
\begin{align}
&\begin{pmatrix}
1\\ \frac{W_{\mathfrak{T}_t^{(\theta,\ell,i)}}^{(\theta,\ell,i)} - W_t^{(\theta,\ell,i)}}{\mathfrak{T}_t^{(\theta,\ell,i)}-t}
\end{pmatrix} \frac{(f \circ U_{\ell,m}^{(\theta,\ell,i)})\left(\mathfrak{T}_t^{(\theta,\ell,i)}, \cdot+W_{\mathfrak{T}_t^{(\theta,\ell,i)}}^{(\theta,\ell,i)} - W_t^{(\theta,\ell,i)}\right)}{m^{n+1-\ell}\varrho(t,\mathfrak{T}_t^{(\theta,\ell,i)})} \nonumber
\\
&
\in\mathfrak{R}_a\left(\left\{
\varphi\in \mathcal{N}\colon \depthRes(\varphi)\leq 1+ c+c(100m)^\ell+1,\,
\maxdimRes (\varphi)\leq \max\{d+1,c, 2cd(\ell+1)\}
\right\}\right)\nonumber\\
&=\mathfrak{R}_a\left(\left\{
\varphi\in \mathcal{N}\colon \depthRes(\varphi)\leq 2+ c+c(100m)^\ell,\,
\maxdimRes (\varphi)\leq  2cd(\ell+1)
\right\}\right).
\end{align}
Similarly, for all 
$\theta\in \Theta$, $t\in [0,T)$,
$\ell\in [1,n]\cap\Z$, $i\in \N$  we have that
\begin{align}
&
 \begin{pmatrix}
1\\ \frac{W_{\mathfrak{T}_t^{(\theta,\ell,i)}}^{(\theta,\ell,i)} - W_t^{(\theta,\ell,i)}}{\mathfrak{T}_t^{(\theta,\ell,i)}-t}
\end{pmatrix} \frac{(f \circ U_{\ell-1,m}^{(\theta,-\ell,i)})\left(\mathfrak{T}_t^{(\theta,\ell,i)}, \cdot +W_{\mathfrak{T}_t^{(\theta,\ell,i)}}^{(\theta,\ell,i)} - W_t^{(\theta,\ell,i)}\right)}{m^{n+1-\ell}\varrho(t,\mathfrak{T}_t^{(\theta,\ell,i)})}\nonumber\\
&
\in\mathfrak{R}_a\left(\left\{
\Theta\in \mathcal{N}\colon \depthRes(\Theta)\leq 1+c+c(100m)^{\ell-1}+1,\,
\maxdimRes (\Theta)\leq \max\{d+1,c, 2cd\ell\}
\right\}\right)
\nonumber\\
&=\mathfrak{R}_a\left(\left\{
\varphi\in \mathcal{N}\colon \depthRes(\varphi)\leq 2+ c+c(100m)^{\ell-1},\,
\maxdimRes (\varphi)\leq  2cd\ell
\right\}\right).\label{k09}
\end{align}
Combining Lemma~\ref{p10}, \eqref{k11},
and \eqref{k08}--\eqref{k09} shows for all 
$\theta\in \Theta$, $t\in [0,T)$ that
\begin{align}
 U_{n+1,m}^\theta(t,\cdot)   &= \sum_{i=1}^{m^{n+1}} \begin{pmatrix}
1\\ \frac{W_T^{(\theta,0,-i)} - W_t^{(\theta,0,-i)}}{T-t}
\end{pmatrix} \frac{g\left(\cdot+W_T^{(\theta,0,-i)} - W_t^{(\theta,0,-i)}\right)}{m^{n+1}} \nonumber\\
    &\quad - \sum_{i=1}^{m^{n+1}} \begin{pmatrix}
0\\ \frac{W_T^{(\theta,0,-i)} - W_t^{(\theta,0,-i)}}{T-t}
\end{pmatrix} \frac{g}{m^{n+1}} \nonumber\\
        &\quad + \sum_{\ell=0}^{n} \sum_{i=1}^{m^{n+1-\ell}} \begin{pmatrix}
1\\ \frac{W_{\mathfrak{T}_t^{(\theta,\ell,i)}}^{(\theta,\ell,i)} - W_t^{(\theta,\ell,i)}}{\mathfrak{T}_t^{(\theta,\ell,i)}-t}
\end{pmatrix} \frac{(f \circ U_{\ell,m}^{(\theta,\ell,i)})\left(\mathfrak{T}_t^{(\theta,\ell,i)}, \cdot+W_{\mathfrak{T}_t^{(\theta,\ell,i)}}^{(\theta,\ell,i)} - W_t^{(\theta,\ell,i)}\right)}{m^{n+1-\ell}\varrho(t,\mathfrak{T}_t^{(\theta,\ell,i)})} \nonumber\\
    &\quad - \sum_{\ell=1}^n \sum_{i=1}^{m^{n+1-\ell}} \begin{pmatrix}
1\\ \frac{W_{\mathfrak{T}_t^{(\theta,\ell,i)}}^{(\theta,\ell,i)} - W_t^{(\theta,\ell,i)}}{\mathfrak{T}_t^{(\theta,\ell,i)}-t}
\end{pmatrix} \frac{(f \circ U_{\ell-1,m}^{(\theta,-\ell,i)})\left(\mathfrak{T}_t^{(\theta,\ell,i)}, \cdot+W_{\mathfrak{T}_t^{(\theta,\ell,i)}}^{(\theta,\ell,i)} - W_t^{(\theta,\ell,i)}\right)}{m^{n+1-\ell}\varrho(t,\mathfrak{T}_t^{(\theta,\ell,i)})}\nonumber\\
&\in \mathfrak{R}_a\left(\left\{
\varphi\in \mathcal{N}\colon \depthRes(\varphi)\leq L,\,
\maxdimRes (\varphi)\leq D
\right\}\right),\label{k06}
\end{align}
where $L,D\in \R$ satisfy that
\begin{align}
L &= 2 + 2m^{n+1}(c+4) + \sum_{\ell=0}^{n} m^{n+1-\ell} \big(c + c(100m)^\ell + 4\big) + \sum_{\ell=1}^{n} m^{n+1-\ell} \big(c + c(100m)^{\ell-1} + 4\big)\nonumber\\
\end{align}
and
\begin{align}
D= 2d+1+ 2cd(n+1)\leq 2cd(n+2).
\end{align}
We estimate $L$ as follows:
\begin{align}
L &\leq 12 cm^{n+1}+ 5c \sum_{\ell=0}^{n} m^{n+1-\ell} +
cm^{n+1}
\sum_{\ell=0}^{n}100^\ell
+5c\sum_{\ell=1}^{n}m^{n+1-\ell}
+cm^{n+1}\sum_{\ell=1}^{n}100^{\ell-1}\nonumber\\
&\leq 12cm^{n+1}+5c m^{n+1}+5c n m^{n}+2cm^{n+1}\frac{100^{n+1}-1}{100-1}\nonumber\\
&\leq 
17cm^{n+1}+10^nc m^{n+1}+\frac{2}{100-1}c(100m)^{n+1}\nonumber\\
&\leq \left[\frac{17}{100}+\frac{1}{10}+\frac{2}{100-1}\right]c(100m)^{n+1}\nonumber\\
&\leq c(100m)^{n+1}.\label{k07}
\end{align}
Combining \eqref{k06}--\eqref{k07} we establish the induction step. This completes the proof of Proposition~\ref{p13}.
\end{proof}

Once we can control the maximum dimension and the length of the residual neural network, the remaining proof for Theorem \ref{m01} is now similar to that for FNNs. (cf. the proof of \cite[Theorem 1.2]{neufeld2024rectified}).

\begin{proof}[Proof of Theorem~\ref{m01}]
We  follow   the proof of 
\cite[Theorem 1.2]{neufeld2024rectified} in \cite[Section~4]{neufeld2024rectified} and  recall here some important points and notations for convenience.
As in the  case of FNNs in the proof of  \cite[Theorem 1.2]{neufeld2024rectified}, we introduce the MLP approximations that numerically solve the PDEs.
Let $\Theta=\cup_{n\in \N}\Z^n$ and let
$\varrho \colon[0,T]^2\to\R$ be a function satisfying for all $t\in [0,T)$, $s\in (t,T)$ that
$
\varrho(t,s)=\frac{1}{\mathrm{B}(\tfrac{1}{2},\tfrac{1}{2})}\frac{1}{\sqrt{(T-s)(s-t)}}.
$
Let $ ( \Omega, \mathcal{F},(\F_t)_{t\in[0,T]}, \P )$
be a filtered probability space which satisfies the usual conditions.
For every $d\in \N$ let
$
  W^{d, \theta }\colon [0,T] \times \Omega \to \R^d 
$, 
$ \theta \in \Theta $,
be independent 
$(\mathbb{F}_t)_{t\in[0,T]}$-Brownian motions.
Let $\mathfrak{t}^\theta\colon \Omega\to(0,1)$, $\theta\in \Theta$, be 
i.i.d.\ random variables which satisfy
for all $b\in (0,1)$
that 
$
\P(\mathfrak{t}^0\le b)=\frac{1}{\mathrm{B}(\tfrac{1}{2},\tfrac{1}{2})}\int_0^b \frac{dr}{\sqrt{r(1-r)}}.
$
Assume that the families
$(W^{d,\theta})_{d\in \N,\theta \in \Theta}$ and $(\mathfrak{t}^\theta)_{\theta \in \Theta}$
are independent. Let $\mathfrak{T}^{\theta}\colon [0,T)\times \Omega\to [0,T)$, $\theta\in\Theta$, be the random fields which
 fulfil for all  $t\in [0,T)$ 
that $\mathfrak{T}^{\theta} _t = t+ (T-t)\mathfrak{t}^{\theta}$.
Let
$ 
  {U}_{ n,m, \varepsilon}^{d,\theta }
  \colon[0,T)\times\R^d\times\Omega\to\R^{1+d}
$,
$d\in \N$,
$n,m\in\Z$, $\theta\in\Theta$, $\varepsilon\in (0,1)$, be the MLP approximations produced by the input functions
$f_\varepsilon^d$, $g^d_\varepsilon$, i.e., 
for all 
$
  d,n,m \in \N
$,
$ \theta \in \Theta $,
$ t\in [0,T)$,
$x \in \R^d$, $\varepsilon\in (0,1)$ we have
that $
{U}_{-1,m,\varepsilon}^{d,\theta}(t,x)={U}_{0,m,\varepsilon}^{d,\theta}(t,x)=0$ and
\begin{align}  
&{U}_{n,m,\varepsilon}^{d,\theta}(t,x)
=\begin{pmatrix}
g^d_\varepsilon(x)\\ 0 
\end{pmatrix} + \sum_{i=1}^{m^n}
\begin{pmatrix}
1\\\frac{W^{d,(\theta, 0, -i)}_{T}- W^{d,(\theta, 0, -i)}_{t}
  }{ T - t }
\end{pmatrix}\frac{\big(g_\varepsilon^d(x+W^{d,(\theta,0,-i)}_T-W^{d,(\theta,0,-i)}_t)-g_\varepsilon^d(x)\big)}{m^n}\nonumber\\
&+\sum_{\ell=0}^{n-1}\sum_{i=1}^{m^{n-\ell}}
 \begin{pmatrix}
  1 \\
  \frac{ 
  W_{\mathfrak{T}^{(\theta, \ell,i)}_t}^{d,(\theta,\ell,i)}- W^{d,(\theta,\ell, i)}_{t}
  }{ \mathfrak{T}^{(\theta, \ell,i)}_t-t}
\end{pmatrix}
\frac{  \left(f^d_\varepsilon\circ {U}_{\ell,m,\varepsilon}^{d,(\theta,\ell,i)}-\1_{\N}(\ell)f^d_\varepsilon\circ  {U}_{\ell-1,m,\varepsilon}^{d,(\theta,-\ell,i)}\right)
(\mathfrak{T}^{(\theta,\ell,i)}_t,x+W_{\mathfrak{T}^{(\theta, \ell,i)}_t}^{d,(\theta,\ell,i)}-W_t^{d,(\theta,\ell,i)})} {m^{n-\ell}\varrho(t,\mathfrak{T}^{(\theta, \ell,i)}_t)}
.
 \label{d02b} \end{align}
Repeating the calculations in  \cite[Displays (94)--(122)]{neufeld2024rectified}  ensures the existence of $\kappa\in (0,\infty)$ which satisfies  for all $d,n,m\in \N$, $\varepsilon\in (0,1)$ 
that
\begin{align}
&\left(
\int_{[0,1]^d}
\sum_{\nu=0}^{d}
\left\lVert\Lambda^d_\nu(T)\pr^d_\nu(
U^{d,0}_{n,m,\varepsilon}(0,x)-u^d(0,x))
\right\rVert_2^2dx\right)^\frac{1}{2}\nonumber\\
&\leq 
\left(
e^\frac{m^3}{6}m^{-\frac{n}{2}}8^ne^{nc^2T}
+10 c^2d^{2c}\varepsilon \mathrm{B}(1-\tfrac{q}{2},\tfrac{1}{2})
\right)\kappa d^\kappa\label{d17}
\end{align}
(cf. \cite[Display (122)]{neufeld2024rectified}).
For every $d\in \N$, $\epsilon\in (0,1)$ define  $N_{d,\epsilon}\in \N$, $\varepsilon_{d,\epsilon}\in (0,1)$ by
\begin{align}
N_{d,\epsilon}=\inf\!\left\{n\in \N\cap[2,\infty)\colon 
(2e)^\frac{n}{6}n^{-\frac{n}{6}}8^n e^{nc^2T}\kappa d^\kappa\leq \frac{\epsilon}{2}
\right\}\label{d14}
\end{align}
and 
\begin{align}\label{d15}
\varepsilon_{d,\epsilon}= \frac{\epsilon}{20 c^2d^{2c} \mathrm{B}(1-\tfrac{q}{2},\tfrac{1}{2})
\kappa d^\kappa}.
\end{align}Note that since $(n^{n/2})_{n\in \N}$ grows faster than any exponential sequence, we have for all $d\in \N$, $\epsilon\in(0,1)$ that $N_{d,\epsilon}<\infty$.
This,  \eqref{d17}--\eqref{d15}, and Fubini's theorem demonstrate for all $d\in \N$, $\epsilon\in (0,1)$ that
\begin{align}
&\left(
\E \!\left[
\int_{[0,1]^d}\sum_{\nu=0}^{d}
\left\lvert\Lambda^d_\nu(T)\pr^d_\nu(
U^{d,0}_{N_{d,\epsilon},\lfloor\lvert N_{d,\epsilon}\rvert^\frac{1}{3}\rfloor,\varepsilon_{d,\epsilon}}(0,x)-u^d(0,x))
\right\rvert^2dx\right]\right)^\frac{1}{2}
\nonumber\\
&
=\left(
\int_{[0,1]^d}
\sum_{\nu=0}^{d}
\E\!\left[
\left\lvert\Lambda^d_\nu(T)\pr^d_\nu(
U^{d,0}_{N_{d,\epsilon},\lfloor\lvert N_{d,\epsilon}\rvert^\frac{1}{3}\rfloor,\varepsilon_{d,\epsilon}}(0,x)-u^d(0,x))
\right\rvert^2\right]dx\right) ^\frac{1}{2}\nonumber\\
&\leq
\left(
(2e)^\frac{N_{d,\epsilon}}{6}
\lfloor N_{d,\epsilon}
\rfloor^{-\frac{1}{3}\frac{N_{d,\epsilon}}{2}}8^{N_{d,\epsilon}}e^{N_{d,\epsilon}c^2T}
+10 c^2d^{2c}\varepsilon_{d,\epsilon} \mathrm{B}(1-\tfrac{q}{2},\tfrac{1}{2})
\right)\kappa d^\kappa\nonumber\\
&\leq
\left(
(2e)^\frac{N_{d,\epsilon}}{6}\lvert N_{d,\epsilon}\rvert^{-\frac{N_{d,\epsilon}}{6}}8^{N_{d,\epsilon}}e^{N_{d,\epsilon}c^2T}
+10 c^2d^{2c}\varepsilon_{d,\epsilon} \mathrm{B}(1-\tfrac{q}{2},\tfrac{1}{2})
\right)\kappa d^\kappa\nonumber\\
&
\leq \frac{\epsilon}{2}+\frac{\epsilon}{2}=\epsilon.
\end{align}
This ensures for all $d\in \N$, $\epsilon\in (0,1)$  that there exists $\omega_{d,\epsilon}\in \Omega$ such that
\begin{align}\label{d24}
\int_{[0,1]^d}\sum_{\nu=0}^{d}
\left\lvert\Lambda^d_\nu(T)\pr^d_\nu(
U^{d,0}_{N_{d,\epsilon},\lfloor\lvert N_{d,\epsilon}\rvert^\frac{1}{3}\rfloor,\varepsilon_{d,\epsilon}}(0,x,\omega_{d,\epsilon})-u^d(0,x))
\right\rvert^2dx\leq \epsilon^2.
\end{align}
Next, Proposition~\ref{p13}
(used for every $d,\epsilon\in (0,1)$ with
$m\gets N_{d,\epsilon}$,
 $W^{\theta}\gets W^{d,\theta}$,
$(U_{n,m}^\theta)_{\theta\in \Theta,n\in\N_0,m\in \N}\gets (U^{d,\theta}_{n,m,\varepsilon_{d,\epsilon}})_{\theta\in \Theta,n\in\N_0,m\in \N}$, 
$\omega\gets \omega_{d,\epsilon}$,
$n\gets N_{d,\epsilon}$, $t\gets 0$, $\theta\gets 0$
in the notation of Proposition~\ref{p13}) implies the existence of 
$(\Psi_{d,\epsilon})_{d\in \N,\epsilon\in (0,1)}\subseteq \mathcal{N}$ which satisfies
for all
$d\in \N$, $\epsilon\in (0,1)$ that 
\begin{align}\label{s01}
\depthRes(\Psi_{d,\epsilon})\leq cd^c\varepsilon_{d,\epsilon}^{-c}(100
\lvert N_{d,\epsilon}\rvert^\frac{1}{3})^{N_{d,\epsilon}}, \quad \maxdimRes (\Psi_{d,\epsilon})
\leq 2cd^c\varepsilon^{-c}_{d,\epsilon}d(N_{d,\epsilon}+1), 
\end{align}
and
\begin{align}
\mathfrak{R}_a(\Psi_{d,\epsilon})= U^{d,0}_{N_{d,\epsilon},\lfloor\lvert N_{d,\epsilon}\rvert^\frac{1}{3}\rfloor,\varepsilon_{d,\epsilon}}(0,\cdot,\omega_{d,\epsilon}).\label{s02}
\end{align}
Next, \eqref{d14} implies for all $d\in \N$, $\epsilon\in (0,1)$ that
\begin{align}
\epsilon&\leq 2
(2e)^\frac{N_{d,\epsilon}-1}{6}(N_{d,\epsilon}-1)^{-\frac{N_{d,\epsilon}-1}{6}}8^{N_{d,\epsilon}-1} e^{(N_{d,\epsilon}-1)c^2T}\kappa d^\kappa\nonumber\\
&\leq 2
(2e)^\frac{N_{d,\epsilon}}{6}(N_{d,\epsilon}-1)^{-\frac{N_{d,\epsilon}-1}{6}}8^{N_{d,\epsilon}} e^{N_{d,\epsilon}c^2T}\kappa d^\kappa.
\end{align}This, a simple estimate (cf. Remark~\ref{r01}), and \eqref{s01} prove for all $d\in \N$, $\gamma,\epsilon\in (0,1)$ that
\begin{align}
\mathfrak{P}(\Psi_{d,\epsilon}) &\leq 4\depthRes(\Psi_{d,\epsilon})\maxdimRes ^2(\Psi_{d,\epsilon})\nonumber\\&\leq 4
cd^c\varepsilon_{d,\epsilon}^{-c}(100
\lvert N_{d,\epsilon}\rvert^\frac{1}{3})^{N_{d,\epsilon}}
\left(2cd^c\varepsilon^{-c}_{d,\epsilon}d(N_{d,\epsilon}+1)\right)^2
\nonumber
\\&\leq
64 c^3d^{3c+2}100^{N_{d,\epsilon}}(N_{d,\epsilon})^{\frac{N_{d,\epsilon}}{3}}
N_{d,\epsilon}^2\varepsilon_{d,\epsilon}^{-3c}\nonumber\\
&\leq 64 c^3d^{3c+2}100^{N_{d,\epsilon}}(N_{d,\epsilon})^{\frac{N_{d,\epsilon}}{3}}
N_{d,\epsilon}^2
\left( \frac{\epsilon}{20 c^2d^{2c} \mathrm{B}(1-\tfrac{q}{2},\tfrac{1}{2})
\kappa d^\kappa}\right)^{-3c}\nonumber\\
&\leq 64c^3d^{3c+2}(20 c^2d^{2c} \mathrm{B}(1-\tfrac{q}{2},\tfrac{1}{2})
\kappa d^\kappa)^{3c}
100^{N_{d,\epsilon}}(N_{d,\epsilon})^{\frac{N_{d,\epsilon}}{3}}
N_{d,\epsilon}^2\epsilon^{-(3c+2+\gamma)}\epsilon^{2+\gamma}\nonumber\\
&\leq 64c^3d^{3c+2}(20 c^2d^{2c} \mathrm{B}(1-\tfrac{q}{2},\tfrac{1}{2})
\kappa d^\kappa)^{3c}
100^{N_{d,\epsilon}}(N_{d,\epsilon})^{\frac{N_{d,\epsilon}}{3}}
N_{d,\epsilon}^2
\epsilon^{-(3c+2+\gamma)}\nonumber\\&\quad\left(2
(2e)^\frac{N_{d,\epsilon}}{6}(N_{d,\epsilon}-1)^{-\frac{N_{d,\epsilon}-1}{6}}8^{N_{d,\epsilon}} e^{N_{d,\epsilon}c^2T}\kappa d^\kappa\right)^{2+\gamma}\nonumber\\
&
\leq 
64c^3d^{3c+2}(20c^2d^{2c} \mathrm{B}(1-\tfrac{q}{2},\tfrac{1}{2})
\kappa d^\kappa)^{3c}
(\kappa d^\kappa)^{3}
\epsilon^{-(3c+2+\gamma)}\nonumber\\
&\quad\sup_{n\in \N}\left[100n^\frac{n}{3}n^2
\left(2(2e)^\frac{n}{6}(n-1)^{-\frac{n-1}{6}}8^{n} e^{nc^2T}\right)^{2+\gamma}\right]<\infty
.
\end{align}
This, \eqref{s02}, \eqref{d24}, and the fact that the above supremum is finite complete the proof of Theorem~\ref{m01}.
\end{proof}

\bibliographystyle{acm}
\bibliography{References}

\end{document}